\documentclass[11pt,a4paper]{amsart}
\usepackage[T1]{fontenc}
\usepackage{lmodern}
\usepackage[a4paper,margin=29mm]{geometry}
\usepackage{microtype}
\usepackage{amsmath,amssymb,booktabs,placeins}
\usepackage{xcolor,tikz}
\definecolor{sea}{HTML}{005E62}
\definecolor{rust}{HTML}{99452F}
\definecolor{ink}{HTML}{164968}
\usepackage[bookmarksnumbered,colorlinks=true,linkcolor=ink,
  citecolor=ink,urlcolor=ink]{hyperref}
\hypersetup{
  pdftitle={Algebraic limit cycles of every even degree in cubic polynomial systems},
  pdfauthor={Changjian Liu and Ziwei Zhuang},
  pdfsubject={Algebraic limit cycles of planar polynomial vector fields},
  pdfkeywords={algebraic limit cycle, invariant algebraic curve, cubic system, star node}
}

\numberwithin{equation}{section}
\newtheorem{theorem}{Theorem}[section]
\newtheorem{proposition}[theorem]{Proposition}
\newtheorem{lemma}[theorem]{Lemma}
\newtheorem{corollary}[theorem]{Corollary}
\theoremstyle{remark}
\newtheorem*{remark}{Remark}
\newcommand{\ee}{\mathrm{e}}
\newcommand{\dd}{\,\mathrm{d}}
\newcommand{\diff}{\mathrm{d}}
\newcommand{\XX}{\mathcal X}
\newcommand{\CC}{\mathbb C}
\newcommand{\RR}{\mathbb R}
\newcommand{\art}[2]{\href{https://doi.org/#1}{#2}}
\title[Algebraic limit cycles of every even degree]
{Algebraic limit cycles of every even degree\\ in cubic polynomial systems}
\author[C. Liu]{Changjian Liu}
\address{School of Mathematics (Zhuhai), Sun Yat-sen University,
Zhuhai, 519086, P. R. China}
\email{liuchangj@mail.sysu.edu.cn}
\author[Z. Zhuang]{Ziwei Zhuang}
\address{School of Mathematics and System Science,
Guangdong Polytechnic Normal University, Guangzhou, 510665, P. R. China}
\email{zhuangzw@gpnu.edu.cn}
\thanks{Ziwei Zhuang is the corresponding author.}
\date{}


\begin{document}
\begin{abstract}
For every positive integer $N$, we construct a cubic polynomial system
with integer coefficients whose unique periodic orbit is a hyperbolic
attracting algebraic limit cycle of degree $2N$ and Poincar\'e multiplier
$e^{-4\pi}$. For $N>1$ the curve of least degree containing the cycle
has just one other real point, the origin, of multiplicity $2N-2$.
For each $n\geq 3$ and $N\geq 1$, we also construct a system of degree
$n$ whose unique periodic orbit has algebraic degree $2N$ and the same
multiplier. For systems with
linear part $(x,y)$ and homogeneous nonlinearity of degree $2k+1$,
$k\geq 1$, we show that the possible degrees of algebraic limit cycles
are precisely the positive even divisors of $2k$ and all even integers
greater than $2k$.
\end{abstract}
\maketitle

\section{Introduction}\label{sec:intro}

Consider a planar system $\dot x=P(x,y)$, $\dot y=Q(x,y)$ with
coprime real polynomials $P,Q$. Its degree is $n=\max\{\deg P,\deg Q\}$.
A periodic orbit is the image of a nonconstant periodic solution.
An isolated periodic orbit $\Gamma$ is a limit cycle. It is algebraic
if a nonzero polynomial vanishes on it, and its degree is defined by
\[
 d(\Gamma)=\min\{\deg G\mid 0\ne G\in\RR[x,y],\ G|_{\Gamma}=0\}.
\]

Can the algebraic degree of a limit cycle be arbitrarily large at a
fixed system degree? Chavarriga and Grau \cite[Problem~4.1, p.~13]{CG}
asked for such a family. Llibre and Zhao \cite[Open question~2(i), p.~14209]{LZ07}
and Llibre \cite[Open problem~3(i), p.~24]{L08} asked for the maximum
degree in cubic systems.
We answer both questions with the following cubic family. For a
positive integer $N$, set $E=x^2+2y^2$ and $F=1-E-Nxy$ and consider
\begin{equation}\label{eq:cubic}
 \dot x=xF-yE,\qquad \dot y=yF+xE .
\end{equation}

\begin{theorem}\label{th:cubic}
For every positive integer $N$, the only periodic orbit of
\eqref{eq:cubic} is a hyperbolic attracting algebraic limit cycle
$\Gamma$ of degree $2N$ and Poincar\'e multiplier $\ee^{-4\pi}$.
For $N=1$ the curve of least degree containing $\Gamma$ is the ellipse
$E=1$. For $N\ge2$ the only real point of this curve off $\Gamma$
is the origin, an isolated point of multiplicity $2N-2$.
\end{theorem}

The role of the isolated point is already visible for $N=2$.
In this case the cycle lies on the quartic
\begin{equation}\label{eq:quartic}
 4(x^2+2y^2)^2=5x^2-2xy+7y^2 .
\end{equation}
On each ray from the origin the equation becomes linear in $r^2$
after cancellation of a factor $r^2$. This cancellation is valid on
the orbit, but the quartic is irreducible in $\CC[x,y]$.

The degree of the system and the even degree of its cycle can in fact
be prescribed independently.

\begin{theorem}\label{th:main}
For every pair of integers $n\ge3$ and $N\ge1$, there exists a planar
polynomial differential system of degree $n$ whose only periodic orbit
is a hyperbolic attracting algebraic limit cycle of degree $2N$ with
Poincar\'e multiplier $\ee^{-4\pi}$.
\end{theorem}

Thus the cycle degree is unbounded for every fixed $n\ge3$.
Our construction does not cover quadratic systems.

For quadratic systems, Christopher and Llibre \cite{CL} constructed
irreducible invariant curves of arbitrarily high degree. To obtain an
algebraic limit cycle, one must also show that a real oval of the
curve is an isolated periodic orbit. Examples of quadratic systems
with cycles of degrees five and six and their relation to plane
Cremona maps are discussed in \cite{AFL,CLS}. Cubic systems admit
cycles of degrees four, five and six \cite{LZ07}, and two ovals of a
single quartic can both be limit cycles \cite{BC,LZ07}.
See \cite{L25,LZ21} for surveys.

The construction starts with a rigid system studied in \cite{GGT}.
A change of radius transfers its algebraic oval to a system whose
degree is independent of $N$. The change is in general not birational,
so the degree of the image requires a separate argument. In
Section~\ref{sec:irr} we prove absolute irreducibility by applying
Eisenstein's criterion after restricting the polynomial to a variable
line through the origin.
An explicit return map then identifies the oval and gives its
multiplier. A projective change of coordinates and a separate
construction for small cycle degrees complete the proof of
Theorem~\ref{th:main}.

For the cubic family \eqref{eq:cubic}, the degree of the curve and
its multiplicity at the origin increase together. Their difference
is always two. In Section~\ref{sec:structure} we show that this
identity holds for every irreducible curve containing a periodic
orbit of a system with linear part $(x,y)$ and homogeneous cubic
nonlinearity. We then classify the possible cycle degrees when the
nonlinearity is homogeneous of any fixed odd degree $2k+1$, $k\ge1$.
Section~\ref{sec:examples} illustrates both results with explicit systems.

\subsection*{Minimal degree}
Determining $d(\Gamma)$ amounts to finding a real irreducible curve
$G=0$ containing $\Gamma$. Any polynomial attaining the minimum is
irreducible, since its factors restrict to analytic functions of time,
one of which must vanish identically.
Conversely, suppose that $G\in\RR[x,y]$ is irreducible over $\RR$
and vanishes on a periodic orbit. Then $G$ is absolutely irreducible.
Otherwise two distinct conjugate irreducible factors would vanish on
the entire orbit, contrary to B\'ezout's theorem. By the same theorem,
$G$ divides every polynomial vanishing on the orbit. Thus, for a limit
cycle $\Gamma$, we have $d(\Gamma)=\deg G$. In our constructions we
prove irreducibility directly over $\CC$.

\subsection*{Invariant algebraic curve}
For a polynomial vector field $\XX=P\partial_x+Q\partial_y$, 
an algebraic curve $G=0$ is invariant if $\XX G=KG$ for a polynomial $K$, 
its cofactor \cite[\S II, (27)--(30)]{Darboux}. 
An irreducible algebraic curve containing a periodic orbit is automatically invariant, since $\XX G$ vanishes on the orbit and hence $G\mid\XX G$.

\section{The construction}\label{sec:construction}

For integers $0\le m<N$, let
\begin{align}
 H_m(x,y)&=2\int_0^\infty \ee^{-2\vartheta}
 E(x\cos\vartheta+y\sin\vartheta,\,y\cos\vartheta-x\sin\vartheta)^m
 \dd\vartheta ,\label{eq:H}\\
 L_{N,m}(x,y)&=E(x,y)^N-H_m(x,y).\label{eq:L}
\end{align}
In particular, $H_0=1$. Expanding the integrand gives finitely many
absolutely convergent integrals for the coefficients. Thus $H_m$ is a
homogeneous polynomial of degree $2m$, positive away from the origin.
The curve for system \eqref{eq:cubic} will be $L_{N,N-1}=0$.

\begin{lemma}\label{lem:operator}
The polynomial $H_m$ is the unique homogeneous solution of degree $2m$
of the equation
\begin{equation}\label{eq:operator}
 (-y\partial_x+x\partial_y)H_m+2H_m=2E^m .
\end{equation}
It has rational coefficients and
$1\le H_m(\cos\theta,\sin\theta)\le 2^m$.
\end{lemma}
\begin{proof}
On the unit circle the substitution $\xi=\theta-\vartheta$ gives
\begin{equation}\label{eq:periodic}
 H_m(\cos\theta,\sin\theta)=2\ee^{-2\theta}
 \int_{-\infty}^{\theta}\ee^{2\xi}(1+\sin^2\xi)^m\dd\xi .
\end{equation}
The bounds follow immediately. Since $-y\partial_x+x\partial_y
=\partial_\theta$ on the unit circle, differentiating \eqref{eq:periodic}
with respect to $\theta$ gives \eqref{eq:operator} there and hence
everywhere by homogeneity. On the unit circle the difference of two
solutions satisfies the corresponding homogeneous equation and
therefore has the form $c\ee^{-2\theta}$. Periodicity forces $c=0$.
In the monomial basis,
\eqref{eq:operator} is a nonsingular linear system with integer matrix
and integer right-hand side, so its solution is rational.
\end{proof}

\subsection*{From a rigid system to a fixed degree}
Rigid systems have constant angular velocity after a normalization of time. 
See Gasull and Torregrosa \cite{GT}. For $m>0$ we start from the family of Gasull, Giacomini and Torregrosa \cite[Proposition~3.1, equation~(8)]{GGT}. 
Taking the homogeneous term of degree $2m$ to be $-E^m/m$ and the constant radial coefficient to be $1/m$ gives
\begin{equation}\label{eq:rigid}
 \frac{\diff u}{\diff\theta}=-v+\frac{u}{m}(1-E(u,v)^m),\qquad
 \frac{\diff v}{\diff\theta}= u+\frac{v}{m}(1-E(u,v)^m).
\end{equation}
Here $\theta$ is the polar angle. 
Writing $\rho^2=u^2+v^2$, we get
\[
 \frac{\diff}{\diff\theta}\rho^{-2m}+2\rho^{-2m}
       =2(1+\sin^2\theta)^m .
\]
By \eqref{eq:periodic} the unique periodic solution for $\rho^{-2m}$ is $H_m(\cos\theta,\sin\theta)$. 
In Cartesian coordinates the corresponding orbit is $H_m(u,v)=1$.

Let $k=N-m$. On the punctured plane make the radial substitution
\begin{equation}\label{eq:radial}
 (u,v)=E(x,y)^{-N/(2m)}(x,y).
\end{equation}
It preserves the angle and sends the radius $r$ on each ray to a positive constant times $r^{-k/m}$. 
It is therefore a real analytic diffeomorphism.
By homogeneity,
\[
 E(u,v)^m=E(x,y)^{-k},\qquad
 H_m(u,v)=\frac{H_m(x,y)}{E(x,y)^N}.
\]
The orbit $H_m(u,v)=1$ becomes the nonzero real locus of $L_{N,m}=0$.
To compute the new vector field, use
\[
 \frac{\diff\log\rho}{\diff\theta}
 =\frac{1-E^{-k}}{m},\qquad
 \frac{\diff\log E}{\diff\theta}
 =2\frac{\diff\log r}{\diff\theta}+\frac{2xy}{E}.
\]
Substituting $\rho=rE^{-N/(2m)}$ yields
\[
 \frac{\diff\log r}{\diff\theta}
 =\frac1k\left(E^{-k}-1-\frac{Nxy}{E}\right).
\]
The choice $\dot\theta=kE^k$ clears the denominators and gives
\begin{equation}\label{eq:odd}
 \begin{aligned}
 F_k&=1-E^k-NxyE^{k-1},\\
 \dot x&=xF_k-kyE^k=:P_k,\qquad
 \dot y=yF_k+kxE^k=:Q_k .
 \end{aligned}
\end{equation}
The auxiliary system \eqref{eq:rigid} has degree $2m+1$. 
In \eqref{eq:odd} the degree is $2k+1$ for every $N>k$.

For $k=1$ we recover \eqref{eq:cubic}. The term $-Nxy$ in $F$ comes from differentiating the angular part of $E$. 
A related cubic system of Benterki and Llibre \cite[Theorem~1.1]{BL} has radial factor $1-(x^2-xy+y^2)$ and angular velocity $-(x^2-xy+y^2)$. 
However, its unique limit cycle is nonalgebraic. 
In our family the term $-Nxy$ produces the integer power $(1+\sin^2\theta)^N$ in the integrating factor computed in Section~\ref{sec:odd}.

\section{Absolute irreducibility}\label{sec:irr}

\begin{lemma}\label{lem:irr}
Let $0\le m<N$. The polynomial $L_{N,m}$ is irreducible over $\CC$
if and only if $m>0$ or $(N,m)=(1,0)$.
\end{lemma}
\begin{proof}
If $m=0$, then $L_{N,0}=E^N-1=\prod_{\zeta^N=1}(E-\zeta)$.
For $N=1$, $L_{1,0}=x^2+2y^2-1$ is irreducible by Eisenstein's
criterion in $\CC[y][x]$ with the prime $y-1/\sqrt{2}$.

Suppose $m>0$. Set $y=1$ in \eqref{eq:operator} and use Euler's identity to eliminate $\partial_y H_m$. 
This gives
\begin{equation}\label{eq:univ}
 2(mx+1)H_m(x,1)-(x^2+1)\frac{\diff}{\diff x}H_m(x,1)
 =2(x^2+2)^m .
\end{equation}
Since $H_m(1,0)>0$, the degree of $H_m(x,1)$ is $2m$.
If a root $\alpha$ of $x^2+2$ were a root of $H_m(x,1)$ of multiplicity $a>0$, 
its conjugate would have the same multiplicity, so $a\le m$. 
As $\alpha^2+1\ne0$, the two sides of \eqref{eq:univ} would have orders $a-1$ and $m$ at $\alpha$, respectively.
This contradiction implies that $H_m(x,1)$ is coprime to $x^2+2$. 
Equation \eqref{eq:univ} also implies that every root of $H_m(x,1)$ is simple.

Substitute $x=su$, $y=s$ to obtain
\begin{equation}\label{eq:sub}
 L_{N,m}(su,s)=s^{2m}
 \big((u^2+2)^Ns^{2(N-m)}-H_m(u,1)\big).
\end{equation}
Since $H_m(u,1)$ and $u^2+2$ are coprime, the polynomial
$L_{N,m}(su,s)/s^{2m}$ is primitive in $\CC[u][s]$.
For any root $u_0$ of $H_m(u,1)$, its constant coefficient is
divisible by $u-u_0$ exactly once, its leading coefficient is not
divisible by $u-u_0$, and its intermediate coefficients vanish.
Eisenstein's criterion and Gauss's lemma give irreducibility in $\CC[u,s]$.

If $L_{N,m}(x,y)=U(x,y)V(x,y)$, unique factorization in $\CC[u,s]$
and \eqref{eq:sub} imply that one of $U(su,s)$ and $V(su,s)$
must be of the form $cs^j$.
The substitution is injective, so the original factor is $cy^j$. Since
$L_{N,m}(x,0)$ is not identically zero, $j=0$.
\end{proof}

\section{The periodic orbit and its return map}\label{sec:odd}

We study system \eqref{eq:odd} in this section.
For systems with a star node and a homogeneous nonlinearity,
Lukashevich \cite[\S 3]{Luk} gave a quadrature in polar coordinates.
Existence and uniqueness of periodic orbits in this class were studied in \cite[Theorem~2]{BLS}. 
For related results on hyperbolicity and global dynamics see \cite{CGP,GYZ,VC16} and \cite[Theorem~4.1]{ACL}.
Gin\'e and Grau \cite{GG} used Riccati equations to study the coexistence of algebraic and nonalgebraic cycles. 
Here the radial equation of \eqref{eq:odd} is linear in $r^{2k}$, and we can compute the entire return map.

\begin{proposition}\label{th:odd}
Let $k\ge1$ and either $N>k$ or $(k,N)=(1,1)$.
System \eqref{eq:odd} has degree $2k+1$ and coprime components.
Its only periodic orbit is the nonzero real locus of $L_{N,N-k}=0$.
This orbit has degree $2N$ and multiplier $\ee^{-4\pi}$.
The polynomial $L_{N,N-k}$ satisfies
\begin{equation}\label{eq:cofodd}
 (P_k\partial_x+Q_k\partial_y)L_{N,N-k}
 =2\big((N-k)F_k-kE^k\big)L_{N,N-k}.
\end{equation}
\end{proposition}
\begin{proof}
The coefficient of $y^{2k+1}$ in $P_k$ is $-k2^k$. Since
\begin{equation}\label{eq:det}
 xQ_k-yP_k=k(x^2+y^2)E^k=k(x^2+y^2)(x^2+2y^2)^k ,
\end{equation}
any common complex irreducible factor of $P_k$ and $Q_k$ divides
the homogeneous binary form $(x^2+y^2)E^k$ and hence is linear and
homogeneous. It would have to divide the linear parts of $P_k$ and
$Q_k$, namely $x$ and $y$, simultaneously. This is impossible.

In polar coordinates $(r,\theta)$ with $r>0$,
we have $\dot r=rF_k$ and $\dot\theta=kE^k>0$.
Using $\theta$ as the independent variable gives
\begin{equation}\label{eq:linear}
 \frac{\diff r^{2k}}{\diff\theta}
 +\left(2+\frac{2N\sin\theta\cos\theta}{1+\sin^2\theta}\right)r^{2k}
 =\frac{2}{(1+\sin^2\theta)^k}.
\end{equation}
Set $m=N-k$. For $r(0)=r_0>0$ the integrating factor gives
\begin{equation}\label{eq:solution}
 \ee^{2\theta}(1+\sin^2\theta)^N r^{2k}
 =r_0^{2k}+2\int_0^\theta \ee^{2\xi}(1+\sin^2\xi)^m\dd\xi .
\end{equation}
The right-hand side is positive for $\theta\ge0$. On every compact
forward angular interval, $r$ is bounded above and bounded away from
zero. Hence each turn takes finite time. By \eqref{eq:periodic},
\begin{equation}\label{eq:gap}
 \frac{L_{N,m}}{r^{2m}}
 =(1+\sin^2\theta)^Nr^{2k}-H_m(\cos\theta,\sin\theta)
 =\ee^{-2\theta}\big(r_0^{2k}-H_m(1,0)\big).
\end{equation}
On the positive $x$-axis, the first return map in the coordinate $r^{2k}$ is
\begin{equation}\label{eq:return}
 r_0^{2k}\longmapsto r(2\pi)^{2k}=H_m(1,0)
       +\ee^{-4\pi}\big(r_0^{2k}-H_m(1,0)\big).
\end{equation}
The map and all its positive iterates have the same unique fixed
point $r_0^{2k}=H_m(1,0)$. Since $\dot\theta>0$, each periodic orbit
makes a positive integer number of turns and meets this section.
Hence there is exactly one periodic orbit. The change of coordinate
$r\mapsto r^{2k}$ has nonzero derivative at the corresponding radius
$r_0=\sqrt[2k]{H_m(1,0)}$, so the Poincar\'e multiplier is $\ee^{-4\pi}$.

By \eqref{eq:gap}, the orbit through this point is given in polar coordinates by
\begin{equation}\label{eq:oval}
 L_{N,m}=0,\quad r>0
 \qquad\Longleftrightarrow\qquad
 r=\sqrt[2k]{\frac{H_m(\cos\theta,\sin\theta)}{(1+\sin^2\theta)^N}} .
\end{equation}
By Lemma~\ref{lem:irr} and the minimality argument in
Section~\ref{sec:intro}, the orbit has degree $2N$.

To prove \eqref{eq:cofodd}, observe that by \eqref{eq:linear} and
\eqref{eq:operator}, respectively, the two terms in the difference
$(1+\sin^2\theta)^Nr^{2k}-H_m(\cos\theta,\sin\theta)$
both give $2(1+\sin^2\theta)^m$ when acted on by
$\diff/\diff\theta+2$.
Hence $\ee^{2\theta}L_{N,m}/r^{2m}$ is constant along any solution
with $r>0$, as in \eqref{eq:gap}. Differentiating with respect to time gives
\[
 \begin{aligned}
 (P_k\partial_x+Q_k\partial_y)L_{N,m}
  &=\frac{\diff L_{N,m}}{\diff t}
    =\left(2m\frac{\dot r}{r}-2\dot\theta\right)L_{N,m}\\
  &=2(mF_k-kE^k)L_{N,m}.
 \end{aligned}
\]
Since both sides of \eqref{eq:cofodd} are polynomials, the identity
also holds at the origin.
\end{proof}

\begin{proof}[Proof of Theorem~\ref{th:cubic}]
Take $k=1$ in Proposition~\ref{th:odd}. When $N=1$ we get $E=1$.
For $N>1$ the lowest homogeneous term of $L_{N,N-1}$ is $-H_{N-1}$,
of degree $2N-2$. By Lemma~\ref{lem:operator} and \eqref{eq:oval}
the oval stays a positive distance from the origin. The origin is
therefore an isolated real point of the stated multiplicity.
\end{proof}

\section{Prescribing both degrees}\label{sec:even}

\subsection{A projective change for even system degrees}
Llibre and Zhao \cite[\S 2]{LZ07} used a Poincar\'e transformation
to pass from quadratic to cubic systems while preserving the degree of an algebraic limit cycle. 
We apply the same idea to system \eqref{eq:odd}.
Under the assumptions of Proposition~\ref{th:odd}, the oval satisfies $2^{-N}\le r^{2k}\le2^{N-k}$ by Lemma~\ref{lem:operator} and \eqref{eq:oval}. 
Choose a rational number $0<\varepsilon<2^{-(N-k)/(2k)}$.
Then $1+\varepsilon x>0$ near the oval. 
Set
\begin{equation}\label{eq:proj}
 (X,Y)=\frac{(x,y)}{1+\varepsilon x},\qquad
 (x,y)=\frac{(X,Y)}{1-\varepsilon X},\qquad
 \frac{\diff t}{\diff\tau}=(1-\varepsilon X)^{2k}.
\end{equation}
Write
\[
 (\widehat P,\widehat Q)=(1-\varepsilon X)^{2k+1}
 (P_k,Q_k)\left(\frac{X}{1-\varepsilon X},\frac{Y}{1-\varepsilon X}\right).
\]
The chain rule gives the polynomial system
\begin{equation}\label{eq:even}
 \frac{\diff X}{\diff\tau}=(1-\varepsilon X)\widehat P,\qquad
 \frac{\diff Y}{\diff\tau}=\widehat Q-\varepsilon Y\widehat P .
\end{equation}

\begin{proposition}\label{th:even}
System \eqref{eq:even} has degree $2k+2$ and coprime components.
Its unique periodic orbit has degree $2N$ and multiplier $\ee^{-4\pi}$
and consists of all nonzero real points of the curve
\begin{equation}\label{eq:image}
 \widehat L(X,Y):=E(X,Y)^N-(1-\varepsilon X)^{2k}H_{N-k}(X,Y)=0 .
\end{equation}
\end{proposition}
\begin{proof}
The first component contains the monomial
$\varepsilon k2^k XY^{2k+1}$. Moreover,
\[
 X\frac{\diff Y}{\diff\tau}-Y\frac{\diff X}{\diff\tau}
 =X\widehat Q-Y\widehat P=k(X^2+Y^2)E(X,Y)^k .
\]
The linear parts of the two components of \eqref{eq:even} are $X$ and $Y$, respectively. 
Thus the argument following \eqref{eq:det} again proves coprimality.

The line $1-\varepsilon X=0$ is invariant and cannot contain a nonconstant periodic orbit. 
The coordinate change in \eqref{eq:proj} is a diffeomorphism
\[
 \RR^2\setminus\{1+\varepsilon x=0\}
 \longrightarrow
 \RR^2\setminus\{1-\varepsilon X=0\}.
\]
The unique periodic orbit of \eqref{eq:odd} lies in the domain of this map. 
Conversely, every periodic orbit of \eqref{eq:even} avoids the invariant line and therefore pulls back to a periodic orbit of \eqref{eq:odd}. 
Since the time change is positive off the invariant line, the coordinate
change conjugates the return maps and preserves the multiplier.

Off the line, $\widehat L(X,Y)=(1-\varepsilon X)^{2N}L_{N,N-k}(x,y)$
by \eqref{eq:proj}. On the line, \eqref{eq:image} gives
$\widehat L(1/\varepsilon,Y)=E(1/\varepsilon,Y)^N>0$.
Thus the nonzero real locus of $\widehat L=0$ is precisely the image of the periodic orbit.

$\widehat L$ has degree $2N$, since the coefficient of $Y^{2N}$ is $2^N$. 
Suppose it factors as $U(X,Y)V(X,Y)$ over $\CC$,
with both factors nonconstant. 
Substituting $(X,Y)=(x,y)/(1+\varepsilon x)$ gives
\[
 L_{N,N-k}(x,y)
 =\big[(1+\varepsilon x)^{\deg U}U(X,Y)\big]
  \big[(1+\varepsilon x)^{\deg V}V(X,Y)\big].
\]
The two bracketed factors are polynomials in $x,y$ of degrees at most $\deg U$ and $\deg V$, respectively. 
Since their product has degree $2N=\deg U+\deg V$, both bounds are attained. 
Both factors are therefore nonconstant, contradicting Lemma~\ref{lem:irr}.
This proves absolute irreducibility and hence minimality of the degree.
\end{proof}

To compute the cofactor of $\widehat L$, set
\[
 \widehat K(X,Y)=(1-\varepsilon X)^{2k}
 \left.\big(2(N-k)F_k(x,y)-2kE(x,y)^k\big)
 \right|_{(x,y)=(X,Y)/(1-\varepsilon X)} .
\]
The factor $(1-\varepsilon X)^{2k}$ clears all denominators.
Off the invariant line, \eqref{eq:proj}, \eqref{eq:even} and \eqref{eq:cofodd} give
\[
 \begin{aligned}
 \frac{\diff\widehat L}{\diff\tau}
  &=\frac{\diff}{\diff\tau}
    \big((1-\varepsilon X)^{2N}L_{N,N-k}(x,y)\big)\\
  &=-2N\varepsilon\widehat P\,\widehat L
    +(1-\varepsilon X)^{2N+2k}\frac{\diff L_{N,N-k}}{\diff t}\\
  &=(\widehat K-2N\varepsilon\widehat P)\widehat L .
 \end{aligned}
\]
Consequently the polynomial identity
\[
 \big[(1-\varepsilon X)\widehat P\,\partial_X
   +(\widehat Q-\varepsilon Y\widehat P)\partial_Y\big]\widehat L
   =(\widehat K-2N\varepsilon\widehat P)\widehat L
\]
holds on the entire plane.

\subsection{Cycles of lower degree than the system}\label{sec:small}
When $d=2N<n$ we can prescribe a smooth oval directly.
For general constructions realizing prescribed ovals as hyperbolic
limit cycles see Llibre and Valls \cite{LV}. Here we choose a
Fermat curve and use the symmetry interchanging $x$ and $y$ to keep
the multiplier fixed as $n$ varies.

\begin{proposition}\label{th:small}
Let $d$ be positive and even, $n\ge d+1$, $q=n-d-1$ and $W=x^d+y^d$.
The system
\begin{equation}\label{eq:smallfield}
 (\dot x,\dot y)=(1-W)(1+x^q-y^q)(x,y)
       +\frac{d}{2}(x^2+y^2)(-y^{d-1},x^{d-1})
\end{equation}
has degree $n$ and coprime components. 
Its only periodic orbit is $W=1$, of degree $d$ and multiplier $\ee^{-4\pi}$.
\end{proposition}
\begin{proof}
For $q=0$ the factor $1+x^q-y^q$ is $1$. 
In every case the coefficient of $x^n$ in the first component is $-1$. 
Coprimality follows as in \eqref{eq:det} from the linear parts $x,y$ and the identity
$x\dot y-y\dot x=(d/2)(x^2+y^2)W$.
The polynomial $x^d+y^d-1$ is irreducible over $\CC$ by Eisenstein's criterion in $\CC[y][x]$ with the prime $y-1$. 
Its real locus is a single smooth oval since $d$ is even.

Direct differentiation gives
\[
 \frac{\diff}{\diff t}(W-1)=-dW(1+x^q-y^q)(W-1),
\]
so $W=1$ is invariant. In polar coordinates away from the origin,
$\dot\theta=(d/2)W>0$.
Since $W$ increases strictly along each ray, we can use $(\theta,W)$ as coordinates. 
We have
\begin{equation}\label{eq:smallflow}
 \frac{\diff W}{\diff\theta}=2(1-W)(1+W^{q/d}\phi(\theta)),\qquad
 \phi(\theta)=\frac{\cos^q\theta-\sin^q\theta}
 {(\cos^d\theta+\sin^d\theta)^{q/d}} .
\end{equation}
The integral of $\phi(\theta)$ over a turn is zero by the symmetry
$\theta\mapsto\pi/2-\theta$. Along the periodic solution $W=1$,
the first variation $w_1(\theta)$ satisfies
\[
 w_1'(\theta)=-2(1+\phi(\theta))w_1(\theta),\qquad w_1(0)=1.
\]
Thus the multiplier is $w_1(2\pi)=\ee^{-4\pi}$.

Any other periodic orbit $\Gamma$ would stay in $0<W<1$ or in $W>1$.
The function $1/[2(1-W)W^{q/d}]$ has an antiderivative on each of
these intervals. Since $\theta$ increases by an integer multiple of
$2\pi$ along $\Gamma$, the integral of $\phi$ vanishes. Dividing
\eqref{eq:smallflow} by $2(1-W)W^{q/d}$ and integrating gives
\[
 0=\oint_{\Gamma}\frac{\diff W}{2(1-W)W^{q/d}}
   =\oint_{\Gamma}\left(W^{-q/d}+\phi(\theta)\right)\dd\theta
   =\oint_{\Gamma}W^{-q/d}\dd\theta
   >0 .
\]
This contradiction proves uniqueness.
\end{proof}

\begin{proof}[Proof of Theorem~\ref{th:main}]
For $2N<n$ use Proposition~\ref{th:small}. Otherwise write $n=2k+1$
or $n=2k+2$. Then $N>k$, so Proposition~\ref{th:odd} applies in
the odd case and Proposition~\ref{th:even} in the even case.
\end{proof}

\section{Degrees of algebraic limit cycles in~systems~with~homogeneous~nonlinearities}\label{sec:structure}

For fixed $k\ge1$ and $N>k$, the irreducible curve containing the limit cycle in 
Proposition~\ref{th:odd} is given by
\[
 L_{N,N-k}=E^N-H_{N-k}=0 .
\]
Its defining polynomial has just two homogeneous terms. 
Its degree $d$ and its multiplicity $j$ at the origin satisfy
\begin{equation}\label{eq:degreegap}
 d=2N,\qquad j=2(N-k),\qquad d-j=2k .
\end{equation}
Which of these properties follow from the homogeneity of the nonlinear part of the system? 
We show that the two-term form is necessary and that the identity $d-j=2k$ persists 
whenever the algebraic curve includes the origin. 
When the curve avoids the origin,
a divisibility condition determines the possible degrees.

\begin{theorem}\label{th:structure}
Suppose that $(P,Q)$ is the sum of $(x,y)$ and a homogeneous vector field of degree $2k+1$, with $k\ge1$. 
Let $G\in\RR[x,y]$ be an irreducible polynomial of degree $d$ vanishing on a periodic orbit. 
Its multiplicity $j$ at the origin is the degree of its lowest nonzero homogeneous term,
with $j=0$ if $G(0,0)\ne0$.
Then $G$ has exactly two nonzero homogeneous terms, $G_j$ and $G_d$.
Both $j$ and $d$ are even, and they satisfy
\[
 d\mid 2k\quad\text{if }j=0,\qquad
 d-j=2k\quad\text{if }j>0 .
\]
In particular, $d-j=2$ for $k=1$.
\end{theorem}
\begin{proof}
By the argument in Section~\ref{sec:intro}, $G$ is absolutely irreducible and
$\XX G=KG$, where $\XX = P\partial_x+Q\partial_y$.
It cannot be homogeneous, 
since a homogeneous binary form splits into linear factors over $\CC$ and a line cannot contain a periodic orbit.

Let $z(t)=(x(t),y(t))$ parametrize the orbit with period $T$.
Choose $z(0)$ so that $G_j$, $G_d$ and $xG_x+yG_y$ are all nonzero there. 
Indeed, none of these three polynomials is divisible by $G$.
For the last one, divisibility would make it a constant multiple of $G$, 
forcing homogeneity by Euler's identity. 
Now by B\'ezout's theorem, each of the three polynomials vanishes at only finitely many points of the orbit.
Thus $G(sz(0))$ has degree $d$ in $s$, 
has a root of multiplicity $j$ at $s=0$ when $j>0$, 
and has a simple root at $s=1$.

Take any nonzero complex root $s_0$ of $G(sz(0))$. We first show that
$s_0^{2k}=1$. Consider
\begin{equation}\label{eq:rootflow}
 s(t)^{2k}=1+(s_0^{2k}-1)\ee^{-2kt},\qquad s(0)=s_0 .
\end{equation}
The right-hand side is nonzero at $t=0$ and can vanish at most once
for real $t$. Hence it is nonzero throughout at least one of the
half-lines $t\ge0$ and $t\le0$. On that half-line we can choose a
smooth branch $s(t)$ through $s_0$. Differentiating \eqref{eq:rootflow}
gives $\dot s=s^{1-2k}-s$. By homogeneity of the nonlinear part, we have
\[
 \frac{\diff}{\diff t}(sz)=s^{-2k}(P(sz),Q(sz)),\qquad
 \frac{\diff}{\diff t}G(sz)=s^{-2k}K(sz)G(sz).
\]
Since $G(s_0z(0))=0$, the second equation gives $G(s(t)z(t))=0$
throughout the chosen half-line. At $t=T,2T,\ldots$ or $t=-T,-2T,\ldots$, as appropriate,
periodicity gives $G(s(t)z(0))=0$. If $s_0^{2k}\ne1$, the values of $s(t)^{2k}$ at
these times would be pairwise distinct by \eqref{eq:rootflow}.
This would give infinitely many roots of $G(sz(0))$, a contradiction.
This proves $s_0^{2k}=1$.

We may now take $s(t)=s_0$. Since $G(s_0x,s_0y)$ vanishes on the
orbit and has the same degree as $G$, B\'ezout's theorem gives
$G(s_0x,s_0y)=\lambda G(x,y)$ for some $\lambda\in\CC\setminus\{0\}$.
Conversely, every nonzero scalar with this property is a root of
$G(sz(0))$. Differentiating $G(s_0s z(0))=\lambda G(sz(0))$ at $s=1$
gives
\[
 s_0\left.\frac{\diff}{\diff s}G(sz(0))\right|_{s=s_0}
 =\lambda\left.\frac{\diff}{\diff s}G(sz(0))\right|_{s=1}\ne0 .
\]
Thus all nonzero roots are simple. The proportionality property is
preserved under multiplication and inversion, so the $d-j$ nonzero
roots form a subgroup of the $2k$-th roots of unity.
Hence $(d-j)\mid 2k$. Taking $s_0$ to be a generator of this subgroup
and comparing homogeneous terms, we obtain $s_0^i=s_0^j$ whenever
$G_i\ne0$. Thus $d-j$ divides $i-j$. Since $j\le i\le d$, only $i=j$
and $i=d$ are possible.
Hence $G=G_j+G_d$.

If the angular velocity vanished at a point of the orbit, homogeneity
of $xQ-yP$ would make the line through that point and the origin
invariant. By uniqueness of solutions the orbit would lie on that
line, which is impossible. Thus the polar angle is strictly monotone
and the orbit meets every ray. If either $G_j$ or $G_d$ vanished
in a real direction, the other would vanish there as well, since
$G=0$ where the orbit meets the corresponding ray. Both forms would
then have a common linear factor, contradicting irreducibility.
Hence both \(j\) and \(d\) are even, since every real homogeneous polynomial of odd degree in two variables vanishes in some real direction.

Finally, if $d-j<2k$, the nonlinear part of the vector field makes
no contribution in degrees $j$ and $d$ of $\XX G$. Comparison with
$KG$ in these degrees gives
\[
 K(0,0)=j,\qquad K_{d-j}G_j=(d-j)G_d ,
\]
where the subscript denotes the homogeneous part of that degree.
Then $G_j$ divides $G_d$ and hence $G$. Irreducibility of $G$ forces
$j=0$. Together with $(d-j)\mid 2k$ this proves the two assertions.
\end{proof}

\begin{remark}
Algebraic limit cycles in this class were also studied in
\cite[Proposition~1]{VC20}, \cite[Theorem~2.1(7)]{CV21} and
\cite[Theorem~1(6)]{VC23}. In the cubic case, Theorem~\ref{th:structure}
shows that an algebraic limit cycle has degree two if and only if
the irreducible curve containing it avoids the origin.
\end{remark}

\begin{corollary}\label{cor:spectrum}
For a fixed $k\ge1$, the possible degrees of algebraic limit cycles
in the class of Theorem~\ref{th:structure} are precisely the positive
even divisors of $2k$ and all even integers greater than $2k$.
\end{corollary}
\begin{proof}
By Section~\ref{sec:intro}, the degree of an algebraic limit cycle
is the degree of the irreducible curve containing it. Necessity
therefore follows from Theorem~\ref{th:structure}.
Proposition~\ref{th:odd} realizes every even degree above $2k$.

Let $d$ be an even divisor of $2k$ and set $W=x^d+y^d$. Take
\begin{equation}\label{eq:divisor}
 (\dot x,\dot y)=(1-W^{2k/d})(x,y)
  +k(x^2+y^2)W^{2k/d-1}(-y^{d-1},x^{d-1}).
\end{equation}
The nonlinear part is homogeneous of degree $2k+1$.
Since $\dot\theta=kW^{2k/d}$ off the origin, coprimality follows
as in \eqref{eq:det}. From $\dot W=d\,W(1-W^{2k/d})$ we obtain
\[
 \frac{\diff}{\diff\theta} W^{2k/d}=2(1-W^{2k/d}).
\]
Thus the only periodic orbit is $W=1$. Since the derivative of
$W\mapsto W^{2k/d}$ at $W=1$ is $2k/d\ne0$, the multiplier is
$\ee^{-4\pi}$. The degree of the cycle is $d$ by the irreducibility
argument in Proposition~\ref{th:small}.
\end{proof}

\section{Explicit examples}\label{sec:examples}

Write $H_m=\sum_{i=0}^{2m}a_{im}x^iy^{2m-i}$, with coefficients
outside the range set equal to zero. Comparing coefficients in
\eqref{eq:operator} gives the tridiagonal system
\[
 (2m-i+1)a_{i-1,m}+2a_{im}-(i+1)a_{i+1,m}
 =2[x^i](x^2+2)^m,\qquad 0\le i\le 2m ,
\]
where $[x^i]$ extracts the coefficient of $x^i$.
Lemma~\ref{lem:operator} gives uniqueness. The first four polynomials are
\begin{equation}\label{eq:small}
 \begin{aligned}
 H_0&=1,\qquad 4H_1=5x^2-2xy+7y^2,\\
 20H_2&=33x^4-26x^3y+92x^2y^2-34xy^3+63y^4,\\
 80H_3&=185x^6-210x^5y+765x^4y^2-540x^3y^3\\
      &\hspace{2em}{}+1035x^2y^4-354xy^5+463y^6 .
 \end{aligned}
\end{equation}
In each example below the limit cycle consists of all nonzero real
points of the displayed curve.

\subsection{Cubic systems with cycles of degrees two, four and six}
In expanded form \eqref{eq:cubic} reads
\[
 \begin{aligned}
 \dot x&=x-x^3-(N+1)x^2y-2xy^2-2y^3,\\
 \dot y&=y+x^3-x^2y+(2-N)xy^2-2y^3 .
 \end{aligned}
\]
The positive $x$-axis intercept is $r_0=\sqrt{H_{N-1}(1,0)}$.
For $N=1,2,3$ we obtain the following curves.
\smallskip
\begin{center}
\renewcommand{\arraystretch}{1.35}
\begin{tabular}{@{}cclc@{}}
\toprule
$N$ & $d(\Gamma)$ & \multicolumn{1}{c}{Equation of the curve} & $r_0$\\
\midrule
$1$ & $2$ & $E=1$ & $1$\\
$2$ & $4$ & $4E^2=5x^2-2xy+7y^2$ & $\sqrt5/2$\\
$3$ & $6$ & $20E^3=33x^4-26x^3y+92x^2y^2-34xy^3+63y^4$ & $\sqrt{33/20}$\\
\bottomrule
\end{tabular}
\end{center}
\smallskip
For $N=2$ the system is
\[
 \dot x=x-x^3-3x^2y-2xy^2-2y^3,\qquad
 \dot y=y+x^3-x^2y-2y^3 .
\]
With $G=4E^2-5x^2+2xy-7y^2$, direct differentiation gives
$\XX G=(2-4E-4xy)G$. Moreover,
\[
 G(su,s)=s^2\big(4(u^2+2)^2s^2-(5u^2-2u+7)\big).
\]
The quadratic $5u^2-2u+7$ has discriminant $-136$ and is coprime to
$u^2+2$. Either of its roots gives the Eisenstein prime used in
Lemma~\ref{lem:irr}. Thus \eqref{eq:quartic} gives a concrete case
of $d=4$ and $j=2$ in Theorem~\ref{th:structure}.

\subsection{A quartic system with a quartic cycle}
Take $\varepsilon=1/2$ in \eqref{eq:proj} for the preceding example.
In the even-degree systems below $E=X^2+2Y^2$ and dots denote
derivatives with respect to $\tau$. For $(n,N)=(4,2)$ we get
\[
 \begin{aligned}
 \dot X&=(1-X/2)\big[X(1-X/2)^2-(X+Y)E-2X^2Y\big],\\
 \dot Y&=Y(1-X/2)\big[(1-X/2)^2-E-2XY\big]+(X+Y^2/2)E .
 \end{aligned}
\]
The curve and its intersection with the positive $X$-axis are
\[
 4E^2=(1-X/2)^2(5X^2-2XY+7Y^2),\qquad
 \left(\frac{2\sqrt5}{4+\sqrt5},0\right).
\]

\subsection{Four systems with a cycle of degree eight}
\begin{figure}[!ht]
\centering
\newcommand{\drawovals}[1]{%
\begin{tikzpicture}[x=1.38cm,y=1.38cm,>=stealth]
 \ifnum#1=1 \def\xleft{-2.92}\def\xright{2.00}\else
 \def\xleft{-2.52}\def\xright{2.40}\fi
 \draw[black!45,->] (\xleft,0)--(\xright,0) node[above left,black,font=\scriptsize] {$x$};
 \draw[black!45,->] (0,-1.15)--(0,1.32) node[below right,black,font=\scriptsize] {$y$};
 \draw[black!55] (-2,-.042)--(-2,.042) node[above,black,font=\scriptsize] {$-2$};
 \draw[black!55] (-1,-.042)--(-1,.042) node[above,xshift=2.8pt,black,font=\scriptsize] {$-1$};
 \draw[black!55] (1,.042)--(1,-.042) node[below,black,font=\scriptsize] {$1$};
 \foreach \i in {-1,1} \draw[black!55] (.042,\i)--(-.042,\i) node[left,black,font=\scriptsize] {$\i$};
 \gdef\oddpts{}\gdef\evenpts{}
 \foreach \a in {0,5,...,355}{
   \pgfmathsetmacro{\twiceangle}{cos(2*\a)+sin(2*\a)}
   \pgfmathsetmacro{\fourangle}{cos(4*\a)+2*sin(4*\a)}
   \pgfmathsetmacro{\unitE}{1+sin(\a)*sin(\a)}
   \ifnum#1=1
    \pgfmathsetmacro{\hh}{3.9375-1.734375*\twiceangle+0.1125*\fourangle-(cos(6*\a)+3*sin(6*\a))/320}
    \pgfmathsetmacro{\radiusval}{sqrt(\hh)/(\unitE*\unitE)}
   \else
    \pgfmathsetmacro{\hh}{2.375-0.75*\twiceangle+0.025*\fourangle}
    \pgfmathsetmacro{\radiusval}{sqrt(sqrt(\hh))/\unitE}
   \fi
   \pgfmathsetmacro{\px}{\radiusval*cos(\a)}
   \pgfmathsetmacro{\py}{\radiusval*sin(\a)}
   \pgfmathsetmacro{\pxx}{\px/(1+\px/4)}
   \pgfmathsetmacro{\pyy}{\py/(1+\px/4)}
   \xdef\oddpts{\oddpts (\px,\py)}
   \xdef\evenpts{\evenpts (\pxx,\pyy)}
 }
 \draw[sea,line width=1.05pt] plot[smooth cycle] coordinates {\oddpts};
 \draw[rust,line width=1.05pt,dash pattern=on 3pt off 2pt] plot[smooth cycle] coordinates {\evenpts};
 \fill[black] (0,0) circle (1.65pt);
 \ifnum#1=1
  \node[font=\small] at (-.46,-1.56) {(a)\quad $n=3,4$};
 \else
  \node[font=\small] at (-.06,-1.56) {(b)\quad $n=5,6$};
 \fi
\end{tikzpicture}}
\drawovals{1}\hspace{5mm}\drawovals{2}
\caption{Cycles of degree eight. The solid ovals and their dashed
projective images ($\varepsilon=1/4$) are drawn to the same scale.
The origin is an isolated real point of all four curves.}\label{fig:eight}
\end{figure}
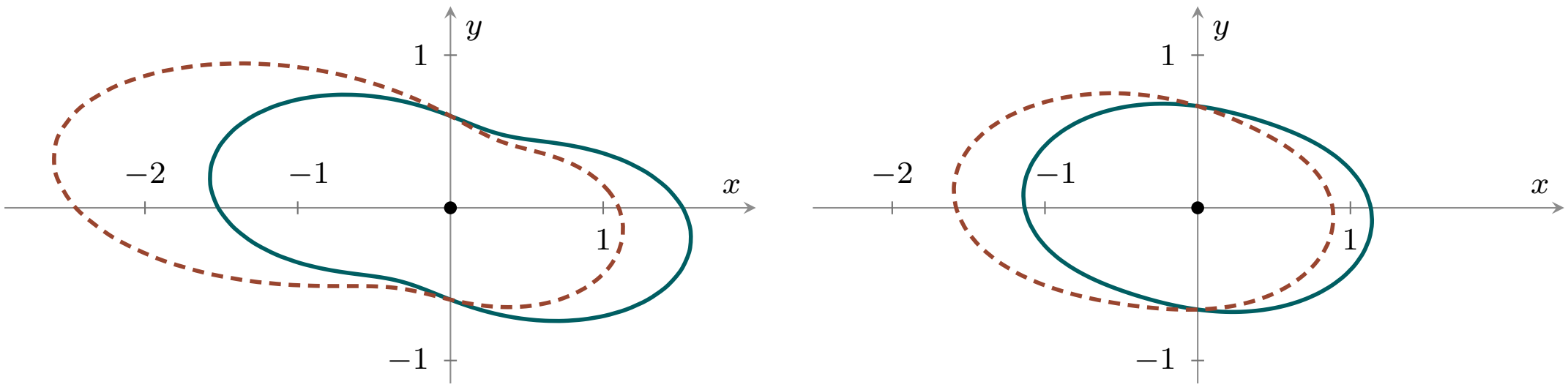

Fix $N=4$ and let $n$ run from three to six. The two projective
changes use $\varepsilon=1/4$. Figure~\ref{fig:eight} compares the
ovals before and after each change.

\smallskip\noindent\textit{Case $(n,N)=(3,4)$.}
The system is
\[
 \dot x=x-(x+y)E-4x^2y,\qquad
 \dot y=y+(x-y)E-4xy^2 .
\]
The curve $E^4=H_3(x,y)$ has multiplicity six at the origin and
positive $x$-intercept $\sqrt{37}/4$.

\smallskip\noindent\textit{Case $(n,N)=(4,4)$.}
The projective image of the preceding system is
\[
 \begin{aligned}
 \dot X&=(1-X/4)\big[X(1-X/4)^2-(X+Y)E-4X^2Y\big],\\
 \dot Y&=Y(1-X/4)\big[(1-X/4)^2-E-4XY\big]+(X+Y^2/4)E .
 \end{aligned}
\]
Its curve is $E^4=(1-X/4)^2H_3(X,Y)$.

\smallskip\noindent\textit{Case $(n,N)=(5,4)$.}
For $k=2$ we have
\[
 \dot x=x-(x+2y)E^2-4x^2yE,\qquad
 \dot y=y+(2x-y)E^2-4xy^2E .
\]
The curve $E^4=H_2(x,y)$ has multiplicity four at the origin and
positive $x$-intercept $(33/20)^{1/4}$.

\smallskip\noindent\textit{Case $(n,N)=(6,4)$.}
Applying \eqref{eq:even} to the quintic system gives
\[
 \begin{aligned}
 \dot X&=(1-X/4)\big[X(1-X/4)^4-(X+2Y)E^2-4X^2YE\big],\\
 \dot Y&=Y(1-X/4)\big[(1-X/4)^4-E^2-4XYE\big]+2(X+Y^2/4)E^2 .
 \end{aligned}
\]
Its curve is $E^4=(1-X/4)^4H_2(X,Y)$.

% Evaluate the trigonometric expansions of H_3 and H_2 on the unit
% circle, then apply the projective transformation to the same points.
\FloatBarrier

\subsection{A quartic cycle in degrees seven and nine}
Put $W=x^4+y^4$. For $(n,N)=(7,2)$, \eqref{eq:smallfield}
gives
\[
 (\dot x,\dot y)=(1-W)(1+x^2-y^2)(x,y)
      +2(x^2+y^2)(-y^3,x^3).
\]
The nonlinear terms have degrees 3, 5 and 7.
By Corollary~\ref{cor:spectrum}, a system with linear part $(x,y)$
and a single homogeneous nonlinear part of degree seven cannot have
a quartic limit cycle, since $4$ does not divide $6$.
For $(n,N)=(9,2)$, however,
\eqref{eq:divisor} gives
\[
 (\dot x,\dot y)=(1-W^2)(x,y)+4(x^2+y^2)W(-y^3,x^3).
\]
Both systems have the same unique periodic orbit $x^4+y^4=1$ and
the same multiplier $\ee^{-4\pi}$.

\section*{Use of generative AI}
OpenAI Codex was used to develop and check parts of the proofs, improve writing, write code for the examples, and plot the ovals.
The authors checked all mathematical arguments and take responsibility for the mathematical claims and their presentation.

\end{document}